\documentclass[11pt,a4paper]{article}
\usepackage[T1]{fontenc}
\usepackage{lmodern,microtype,amsmath,amssymb,amsthm}
\usepackage[margin=1in]{geometry}
\usepackage[colorlinks=true,linkcolor=blue,citecolor=blue,urlcolor=blue]{hyperref}
\usepackage{graphicx}
\hypersetup{pdftitle={Pfaffian graphs with the maximum number of edges}}
\newtheorem{theorem}{Theorem}[section]
\newtheorem{lemma}[theorem]{Lemma}
\newtheorem{proposition}[theorem]{Proposition}
\newtheorem{corollary}[theorem]{Corollary}
\numberwithin{equation}{section}
\newcommand{\pmat}{\operatorname{pm}}
\title{Pfaffian graphs with the maximum number of edges}
\author{%
Xing Feng$^{1}$,
Zejun Huang$^{2}$\thanks{Corresponding author.\newline
E-mail addresses:
qyfengxing@163.com (X. Feng),
zejunhuang@szu.edu.cn (Z. Huang),
jclai1999@163.com (J. Lai),
weigenyan@263.net (W. Yan).},
Jingchao Lai$^{1}$,
Weigen Yan$^{1}$\\[0.5em]
\small $^{1}$ School of Science, Jimei University, Xiamen 361021, China\\
\small $^{2}$ School of Mathematical Sciences, Shenzhen University, Shenzhen 518060, China
}

\date{}

\begin{document}
\maketitle
\begin{abstract}
Gibson conjectured that a simple Pfaffian graph on $2n$ vertices with a
perfect matching has at most $n(n+1)$ edges, and that for $n\ge4$ exactly two graphs attain this bound.
We prove both assertions. For every $n\ge4$, we also construct a
Pfaffian graph on $2n$ vertices with a perfect matching and $n(n+1)-1$
edges that cannot be obtained by deleting an edge from a graph
attaining the bound.
\end{abstract}


\noindent\textbf{(2020) Mathematics Subject Classification.} 05C70, 05C35, 05C20.

\section{Introduction}\label{sec:intro}

Graphs in this paper are finite and simple; digraphs are loopless and have no parallel arcs. A \emph{perfect matching} of a graph is a set of edges incident exactly
once with each vertex. In an orientation of the graph, an even cycle is
\emph{oddly oriented} or \emph{evenly oriented} according as an odd or
an even number of its edges point in the direction of traversal. This
parity is the same in both directions, since the cycle has even length.
An orientation of $G$ is \emph{Pfaffian} if every even cycle $C$ for
which $G-V(C)$ has a perfect matching is oddly oriented. A graph is
\emph{Pfaffian} if it has such an orientation. Kasteleyn used these
orientations to count perfect matchings by evaluating a
Pfaffian~\cite{Kasteleyn1963,Kasteleyn1967}.
For bipartite graphs, this leads to P\'olya's permanent problem and
Little's excluded-subdivision characterization, followed by the
structural and algorithmic results of Robertson, Seymour and Thomas and
of McCuaig~\cite{Gibson1971,Little1975,McCuaig,RST,Thomas}.
For general graphs, Little and Rendl \cite{LittleRendl} studied how gluing and splicing
affect the existence of a Pfaffian orientation.

Gibson \cite{GibsonI,GibsonII} asked for the maximum number of edges in a simple Pfaffian graph
on $2n$ vertices that has a perfect matching. He conjectured the upper bound
$n(n+1)$, exhibited graphs attaining it for every $n\ge2$, and proposed
a characterization of equality for $n\ge4$.  Notice that for the case $n=1$, the only graph is $K_2$, which is trivial. We prove  this conjecture when $n\ge 2$.

Write $[r]=\{1,\ldots,r\}$ for a positive integer $r$. For integers
$1\le k<n$, define $H_n^k$ on vertex set $[2n]$ by the following rule for $i<j$,
\begin{equation}
 \{i,j\}\in E(H_n^k)
 \quad\Longleftrightarrow\quad
 i+j\ge2n\quad\text{or}\quad(i,j)=(n-k,n).
 \label{eq:families}
\end{equation}
\begin{figure}
  \centering
\scalebox{0.16} {\includegraphics{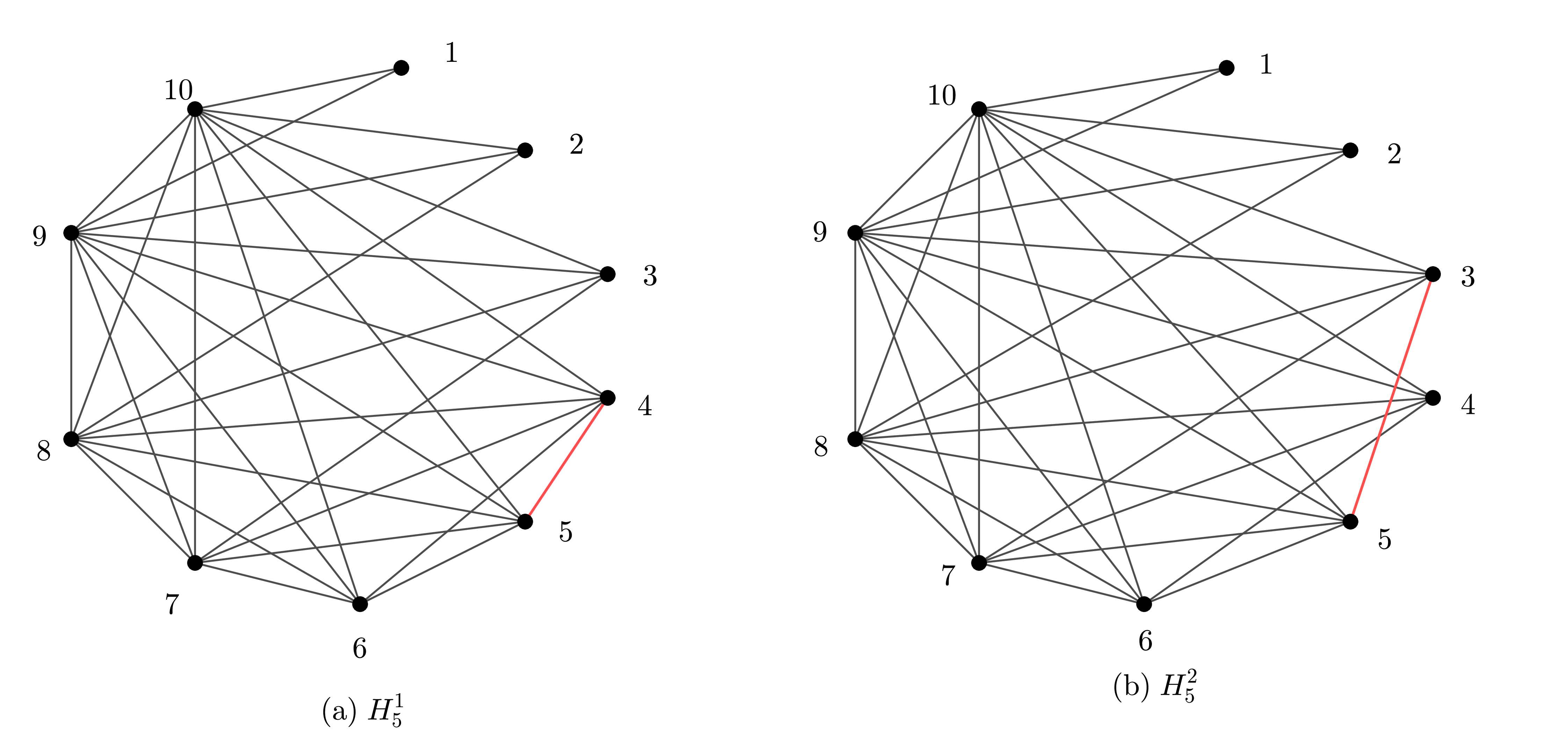}}
\caption{\ Illustration for the graphs $H_5^1$ and $H_5^2$.}\label{H51H52}
\end{figure}
See Fig. \ref{H51H52} for the graphs $H_5^1$ and $H_5^2$. Write $e(G)$ for the number of edges of $G$ and $\pmat(G)$ for its number of perfect matchings.  We write $G\cong H$ when two graphs $G$ and $H$ are isomorphic.  Our main result is as follows.

\begin{theorem}\label{thm:main}
Let $n\ge 2$ be an integer. Suppose $G$ is a Pfaffian graph on $2n$ vertices with a perfect matching. Then $e(G)\le n(n+1)$, with equality if and only if
\[
 G\cong \begin{cases}
 K_4,&if~ n=2;\\
 H_3^1,\ H_3^2~or~ K_{2,2,2},& if~ n=3;\\
 H_n^1~or~ H_n^2,& if~ n\ge 4.
 \end{cases}\] 
\end{theorem}

Gibson \cite{GibsonII,GibsonSNS,GibsonMost} proved the bound for $n\le7$ and determined the graphs
attaining it for $n\le6$.
Gibson~\cite{GibsonMost} also records an equivalent formulation of
his conjecture from~\cite{Gibson1994}. For $n\ge4$, every graph of
maximum size among the Pfaffian graphs on $2n$ vertices with a
perfect matching has a vertex of degree two.

We prove Theorem~\ref{thm:main} by induction on $n$. For $n\ge7$
and $e(G)\ge n(n+1)$, we show that among the maximum cuts containing
a perfect matching there is one whose spanning bipartite graph is
matching covered. We use this graph to find a vertex of degree two
in $G$ whose two neighbors are universal. Deleting this vertex and
either neighbor removes exactly $2n$ edges, so the induction
hypothesis gives both the bound and the characterization of equality.
Section~\ref{sec:onebelow} treats graphs one edge below the bound.

\section{Preliminaries}\label{sec:prelim}

We use the graph terminology of Bondy and Murty~\cite{BM} and the
matching terminology of Lov\'asz and Plummer and of Lucchesi and
Murty~\cite{LP,LM}. For $X\subseteq V(G)$, $G[X]$ is the subgraph
induced by $X$, and $G-X=G[V(G)\setminus X]$. We write $G-u-v$ for
$G-\{u,v\}$. For a vertex $v$, $N_G(v)$ is its set of neighbors
and $d_G(v)=|N_G(v)|$. For a set $S$ in one part of a bipartite graph
$H$, $N_H(S)=\bigcup_{v\in S}N_H(v)$. A vertex is \emph{universal}
if it is adjacent to every other vertex. We denote $K_r$ by the complete
graph and $K_{r_1,\ldots,r_s}$ by the complete multipartite graph
with the indicated part sizes.

For a partition $(A,B)$ of $V(G)$, the \emph{cut} $\delta_G(A)$ is the
set of edges with one end in $A$ and one in $B$. Its \emph{crossing
graph} is the spanning bipartite graph
\[
                  G[A,B]=(V(G),\delta_G(A)).
\]
We call $(A,B)$ \emph{optimal} if $G[A,B]$ has a perfect matching
and $e(G[A,B])$ is maximum subject to this condition. Such a partition
exists whenever $G$ has a perfect matching, since we may put the ends
of each matching edge in opposite parts. Every optimal partition
satisfies $|A|=|B|$.

A connected graph with at least one edge is \emph{matching covered}
if each of its edges belongs to a perfect matching. A subgraph $L$ of $G$
is \emph{conformal} if both $L$ and $G-V(L)$ have perfect matchings,
as in~\cite{LM}. The empty graph has the empty perfect matching.

\begin{lemma}\label{lem:heredity}
{\upshape\cite{GibsonI,LM,Thomas}}
Every conformal subgraph of a Pfaffian graph is Pfaffian. In
particular, every spanning subgraph with a perfect matching is
Pfaffian. The graph $K_{3,3}$ is non-Pfaffian, so a Pfaffian graph
has no conformal subgraph isomorphic to $K_{3,3}$.
\end{lemma}

\begin{theorem}\label{thm:examples}
{\upshape\cite{GibsonI,GibsonII}}
The graph $H_n^1$ is Pfaffian with $n(n+1)$ edges and
$3\cdot2^{n-2}$ perfect matchings for $n\ge2$.
The graph $H_n^2$ is Pfaffian with $n(n+1)$ edges and
$7\cdot2^{n-3}$ perfect matchings for $n\ge3$.
\end{theorem}

\begin{figure}
  \centering
\scalebox{0.6} {\includegraphics{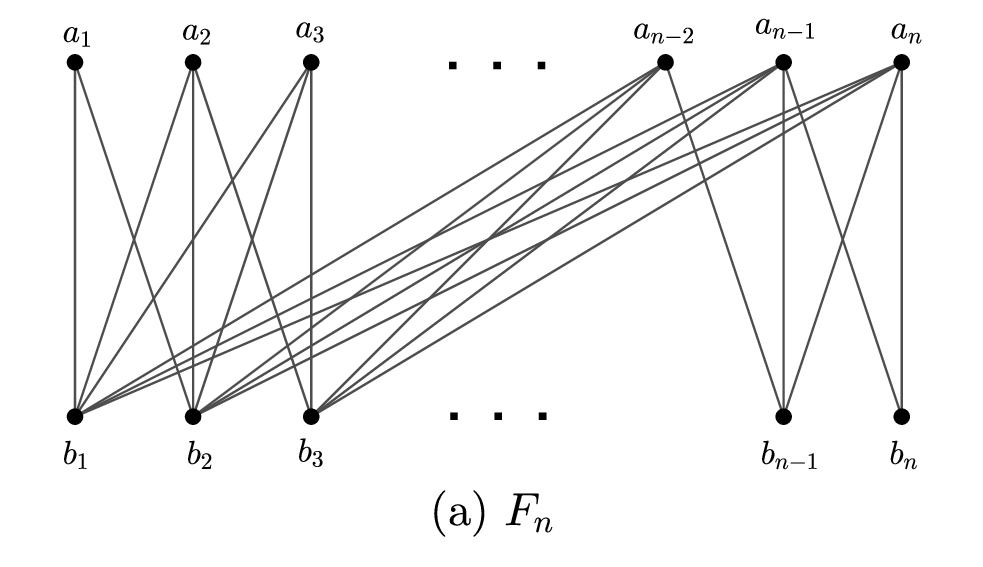}}
\caption{\ Illustration for the graph $F_n$.}\label{Fn}
\end{figure}

For $n\ge1$, let $F_n$ be the bipartite graph with parts
$\{a_1,\ldots,a_n\}$ and $\{b_1,\ldots,b_n\}$ and edges
\begin{equation}
             a_i b_j\in E(F_n)\quad\Longleftrightarrow\quad j\le i+1.
 \label{eq:F}
\end{equation}
In particular, $a_1b_1,\ldots,a_nb_n$ form a perfect matching (see Fig. \ref{Fn}).

\begin{theorem}\label{thm:bipartite}
{\upshape\cite{GibsonI}}
Let $G$ be a bipartite Pfaffian graph on $2n$ vertices with a perfect
matching, where $n\ge1$. Then
\[
             e(G)\le f(n)=\frac{n^2+3n-2}{2},
\]
with equality if and only if $G\cong F_n$.
\end{theorem}

\begin{theorem}\label{thm:smallbound}
{\upshape\cite{GibsonII,GibsonSNS,GibsonMost}}
For $2\le n\le7$, the maximum number of edges in a Pfaffian graph on $2n$
vertices with a perfect matching is $n(n+1)$. Up to isomorphism,
the graphs attaining the bound are $K_4$ for $n=2$,
$H_3^1,H_3^2,K_{2,2,2}$ for $n=3$, and $H_n^1,H_n^2$ for
$4\le n\le6$.
\end{theorem}

A digraph here has no loops or parallel arcs, but opposite arcs are
permitted. Its outdegree and indegree at $v$ are denoted by $d^+(v)$
and $d^-(v)$. It is \emph{strongly connected}, or \emph{strong}, if
each vertex can reach every other vertex by a directed path. A
\emph{strong component} is a maximal strongly connected vertex set.
A digraph is \emph{noneven} if its arcs admit labels in $\{0,1\}$
such that the sum of the labels on every directed cycle is odd.
\begin{figure}
  \centering
\scalebox{0.55} {\includegraphics{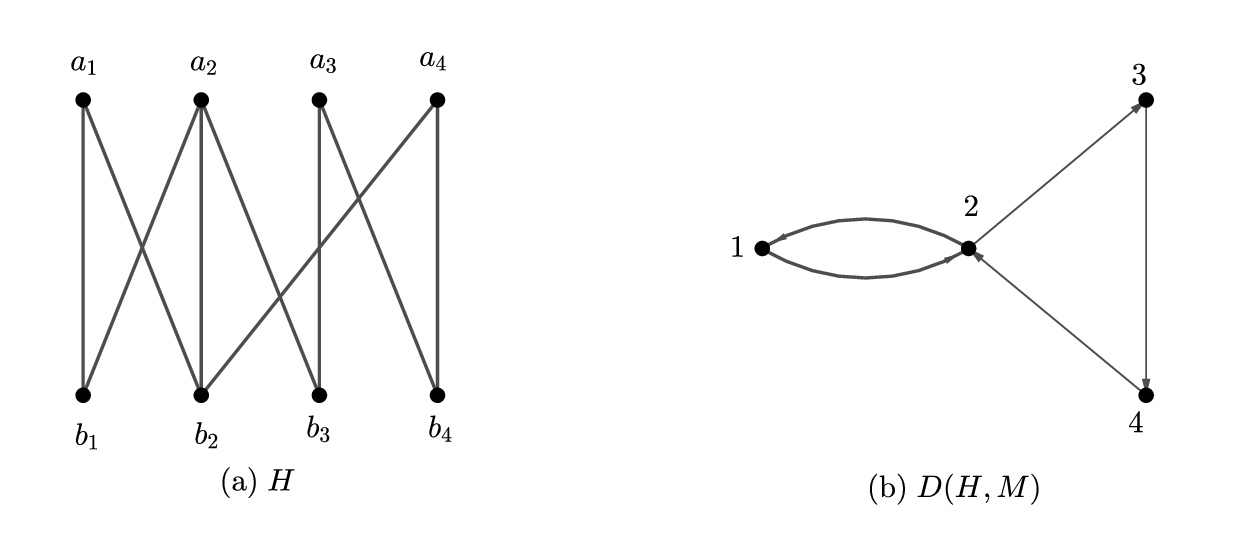}}
\caption{\ A bipartite graph $H$ with a perfect matching and its associated digraph $D(H,M)$.}\label{DHM}
\end{figure}
For a bipartite graph $H$ with parts $A=\{a_1,\ldots,a_n\}$ and
$B=\{b_1,\ldots,b_n\}$ and perfect matching $M=\{a_ib_i:1\le i\le n\}$,
the digraph $D(H,M)$ has vertex set $[n]$ and arc $i\to j$ if and only if
$i\ne j$ and $a_ib_j\in E(H)$. Fig. \ref{DHM} illustrates the construction of
$D(H,M)$ from a bipartite graph $H$ with a perfect matching $M$.

\begin{lemma}\label{lem:digraph}
{\upshape\cite{LP,RST}}
Let $H$ be a bipartite graph with a perfect matching $M$. Then $H$ is
Pfaffian if and only if $D(H,M)$ is noneven. If $H$ is connected,
then $H$ is matching covered if and only if $D(H,M)$ is strong.
If $H$ is matching covered and $S$ is a nonempty proper subset of either
part, then
\begin{equation}
                         |N_H(S)|\ge |S|+1 .
 \label{eq:strictHall}
\end{equation}
\end{lemma}

If $D(H,M)$ is strong, then $H$ is connected, since contracting the
edges of $M$ cannot join distinct components of $H$.

An \emph{extended caterpillar} is the following digraph. Take a path
$x_1\cdots x_\ell$, with $\ell\ge2$, and attach a set $L_i$ of leaves
to each internal vertex $x_i$. Let $L_1=L_\ell=\varnothing$ and
$X_i=\{x_i\}\cup L_i$. Replace every edge of the resulting tree by
two opposite arcs. Between vertices of different sets $X_i,X_j$
whose pair is not a tree edge, add a single arc from the set of larger
index to the set of smaller index. In each $L_i$, choose a linear
order and direct each pair of leaves from the later leaf to the
earlier one.

Let $C_4^*$ denote the digraph obtained from the cycle
$x_1x_2x_3x_4x_1$ by replacing each edge with two opposite arcs,
and let $W_4$ denote the digraph consisting of the directed
cycle $x_1\to x_2\to x_3\to x_4\to x_1$ together with the two
opposite arcs on each of $x_1x_3$ and $x_2x_4$.

\begin{theorem}\label{thm:dense}
{\upshape\cite{LS,Thomassen}}
Every extended caterpillar is noneven. Let $D$ be a strongly connected
noneven digraph on $n\ge4$ vertices with $d^+(v)+d^-(v)\ge n$ at each
vertex $v$. Then $D$ is a subdigraph of an extended caterpillar, or
$n=4$ and $D$ is isomorphic to $C_4^*$ or $W_4$.
\end{theorem}

For another graph-theoretic proof of Gibson's uniqueness result in
terms of noneven digraphs, see Lim and Van Patten~\cite{LimVP}.

\section{The bipartite crossing graph}\label{sec:crossing}

\begin{lemma}\label{lem:core}
Let $H$ be a matching covered Pfaffian bipartite graph with $n\ge4$ vertices
in each part. Suppose that $d_H(a)+d_H(b)\ge n+2$ for every edge $ab$.
Then $H\cong F_n$, with the additional possibility $K_{4,4}$ minus a
perfect matching when $n=4$.
\end{lemma}
\begin{proof}
Fix a perfect matching $M=\{a_ib_i:1\le i\le n\}$ of $H$. By
Lemma~\ref{lem:digraph}, $D=D(H,M)$ is strong and noneven. At vertex
$i$ the outdegree is $d_H(a_i)-1$ and the indegree is $d_H(b_i)-1$,
since the matching edge gives no arc. Their sum is at least $n$.
In each of $C_4^*$ and $W_4$, every vertex has indegree and outdegree
two. If $D$ is one of these digraphs, then $H$ is a $3$-regular spanning
subgraph of $K_{4,4}$, so its missing edges form a perfect matching.

Otherwise, by Theorem~\ref{thm:dense}, $D$ is a subdigraph of an extended
caterpillar $E$ on $t\ge n$ vertices. Form a bipartite graph $B_E$ by giving each vertex
$x$ of $E$ two copies $a_x,b_x$, joining the copies by an edge, and
adding $a_xb_y$ for each arc $x\to y$ of $E$. The edges $a_xb_x$
give a perfect matching whose associated digraph is $E$.
Theorem~\ref{thm:dense} and Lemma~\ref{lem:digraph} show that $B_E$
is Pfaffian. Each unordered pair in $E$ gives one arc, with a second
arc precisely on each of the $t-1$ tree edges. Thus
\[
 e(B_E)=t+\binom t2+(t-1)=f(t).
\]
Theorem~\ref{thm:bipartite} gives $B_E\cong F_t$. By~\eqref{eq:F},
the vertices in one part of $F_t$ have nested neighborhoods, each an
initial segment of the other part in its given order. Either part may
be chosen first, since $a_i\leftrightarrow b_{t+1-i}$ interchanges
the parts of $F_t$.

Let $J$ be the subgraph of $B_E$ induced by the two copies of each
vertex of $D$ in $E$. The retained pairs match $J$ and the other pairs
match $B_E-V(J)$, so $J$ is Pfaffian by Lemma~\ref{lem:heredity}.
It contains $H$ as a spanning subgraph. Restrict the two orders to $J$
and relabel its parts as $A=\{a_1,\ldots,a_n\}$ and
$B=\{b_1,\ldots,b_n\}$. Let $X_i=\{a_1,\ldots,a_i\}$ and
$Y_j=\{b_1,\ldots,b_j\}$. The neighborhoods remain nested initial
segments, so $N_J(a_i)=Y_{d_i}$ with $d_1\le\cdots\le d_n$.
For $i<n$, \eqref{eq:strictHall} gives
\[
       i+1\le |N_H(X_i)|\le |N_J(X_i)|=d_i .
\]
Also $d_n=n$ since the perfect matching of $H$ covers $B$. Hence $J$
contains $F_n$ in these orders. By Theorem~\ref{thm:bipartite},
$e(J)\le f(n)=e(F_n)$, so $J=F_n$.

For $i<n$, the only neighbor of $b_{i+1}$ in $X_i$ is $a_i$, and
$N_J(X_i)=Y_{i+1}$. Thus $a_ib_{i+1}\in E(H)$, since omitting
that edge would give $|N_H(X_i)|\le i$. In $J$ its endpoints have
degrees $i+1$ and $n-i+1$. Their degree sum in $H$ is at least
$n+2$, so both retain every incident edge of $J$. As $i$ runs from
$1$ to $n-1$, this accounts for every edge except possibly $a_nb_1$.
In particular, $a_1b_1\in E(H)$ and $d_H(a_1)=2$. The degree-sum
hypothesis on $a_1b_1$ gives $d_H(b_1)\ge n$, proving $H=F_n$.
\end{proof}

\begin{lemma}\label{lem:parity}
{\upshape\cite{FLparity}}
In every orientation of $K_{2,3}$, at least one of its three
four-cycles is evenly oriented.
\end{lemma}

\begin{lemma}\label{lem:minor}
Let $(A,B)$ be a partition of a Pfaffian graph $G$ such that
$G[A,B]=F_n$ in the labeling of~\eqref{eq:F}, where $n\ge4$.
If $a_1$ has a neighbor in $A$, then every edge of $G[B]$ meets
$\{b_1,b_2\}$. If $b_n$ has a neighbor in $B$, then every edge of $G[A]$
meets $\{a_{n-1},a_n\}$.
\end{lemma}
\begin{proof}
Suppose $a_1a_k,b_sb_t\in E(G)$, with $2\le k\le n$ and
$3\le s<t\le n$. Let $p<q$ be the two smallest indices in
$[n]\setminus\{1,k\}$. Each of $a_1,a_p,a_q$ is adjacent to both
$b_1$ and $b_2$, giving a $K_{2,3}$. We show that its three
four-cycles are conformal.

For $h\in\{p,q\}$, delete $a_1,a_h,b_1,b_2$. Match the remaining
vertices of $A$ in increasing index order to $b_3,\ldots,b_n$.
The $i$th pair is $a_rb_{i+2}$ with $r\ge i+1$, so it is an edge
by~\eqref{eq:F}. This treats the two cycles containing $a_1$.

For the cycle $C$ on $a_p,a_q,b_1,b_2$, first match $a_1$ to $a_k$
and $b_s$ to $b_t$ in $G-V(C)$. The four indices $1,k,p,q$ omitted from $A$
include $1,2,3$. Thus the $i$th remaining index $r_i$ in $A$ is at
least $i+3$. Only four indices are omitted from $B$, so its $i$th
remaining index $s_i$ is at most $i+4$. The edges $a_{r_i}b_{s_i}$
complete the matching by~\eqref{eq:F}, since $s_i\le r_i+1$.

A Pfaffian orientation of $G$ must orient all three four-cycles oddly,
contrary to Lemma~\ref{lem:parity}. This proves the first assertion.
The symmetry $a_i\leftrightarrow b_{n+1-i}$ of $F_n$ gives the second.
\end{proof}

\section{The edge bound and the extremal graphs}\label{sec:bound}

\begin{lemma}\label{lem:exchange}
Let $(A,B)$ be an optimal partition of $V(G)$ and let $H=G[A,B]$.
If $M$ is a perfect matching of $H$ and $X\subseteq V(G)$ is a
union of pairs of vertices matched by $M$, then
\begin{equation}
                 |\delta_G(X)|\le 2|\delta_H(X)| .
 \label{eq:exchange}
\end{equation}
Equality holds if and only if interchanging $A\cap X$ and $B\cap X$
gives an optimal partition.
\end{lemma}
\begin{proof}
The interchange keeps every edge of $M$ in the cut. It removes
the edges of $\delta_H(X)$ from the cut and adds the edges of
$\delta_G(X)\setminus\delta_H(X)$. Thus the size of the cut changes
by $|\delta_G(X)|-2|\delta_H(X)|$, which is nonpositive by optimality
and zero precisely when the new partition is optimal.
\end{proof}

\begin{lemma}\label{lem:components}
Let $G$ be a Pfaffian graph on $2n$ vertices with a perfect
matching and at least $n(n+1)$ edges, where $n\ge2$. Suppose that every conformal induced
subgraph of $G$ on $2r$ vertices has at most $r(r+1)$
edges, where $1\le r<n$. Then $G$ has an optimal partition whose crossing graph is
matching covered.
\end{lemma}
\begin{proof}
Choose an optimal partition $(A,B)$ and a perfect matching $M$ of
$H=G[A,B]$ so that the number $k$ of strong components of $D(H,M)$
is minimum. If $k=1$, the assertion follows from
Lemma~\ref{lem:digraph}. Suppose that $k\ge2$. For each strong
component $C_i$, let $V_i$ be the set of ends of the edges of $M$
corresponding to the vertices of $C_i$. Let $A_i=A\cap V_i$,
$B_i=B\cap V_i$, $G_i=G[V_i]$ and $n_i=|A_i|=|B_i|$.

Fix $i$ and let $s=n_i$ and $t=n-s$. For each $j\ne i$, the
arcs between $C_i$ and $C_j$ can go in only one direction,
otherwise, $C_i\cup C_j$ would be strongly connected. Hence the edges
of $H$ between $V_i$ and $V_j$ all join $A_i$ to $B_j$ or all join
$B_i$ to $A_j$. Thus $|\delta_H(V_i)|\le\sum_{j\ne i}n_i n_j=st$.
The matching $M$ restricts to perfect matchings of $G_i$ and
$G-V_i$, so both graphs are conformal. By hypothesis and
Lemma~\ref{lem:exchange}, we have
\[
\begin{aligned}
 n(n+1)&\le e(G)=e(G_i)+e(G-V_i)+|\delta_G(V_i)|\\
       &\le s(s+1)+t(t+1)+2|\delta_H(V_i)|\\
       &\le s(s+1)+t(t+1)+2st=n(n+1).
\end{aligned}
\]
Equality holds throughout. Thus $e(G_i)=n_i(n_i+1)$. By
Lemma~\ref{lem:exchange}, interchanging $A_i$ and $B_i$ gives another
optimal partition. Since $|\delta_H(V_i)|=st$, the bound $n_i n_j$
is attained for each $j\ne i$. These conclusions hold for every $i$.

Choose two components and number them so that every vertex of $A_1$
is adjacent to every vertex of $B_2$. Let $H'$ be the crossing graph
after interchanging $A_1$ and $B_1$. In $D(H',M)$ the arcs within
$C_1$ are reversed and those within each other $C_i$ are unchanged.
Each $C_i$ therefore remains strongly connected. Since the new partition
is optimal, the minimality of $k$ implies that the $C_i$ are still the
strong components. So
$|\delta_{H'}(V_1)|=|\delta_H(V_1)|=n_1(n-n_1)$.
Thus the same bound for each pair of components gives exactly $n_1n_2$
edges of $H'$ between $V_1$ and $V_2$. In the original notation these
are all the edges joining $A_1$ to $A_2$ or all those joining $B_1$
to $B_2$. Hence every vertex of $A_1$ is adjacent to all of $V_2$
or every vertex of $B_2$ is adjacent to all of $V_1$. Interchanging
$A$ and $B$ and the indices $1$ and $2$ if necessary, we may assume
the former.

Since $M$ restricts to a perfect matching of $H[V_1]$, this graph
is conformal in $G$. By Lemma~\ref{lem:heredity} and
Theorem~\ref{thm:bipartite}, we have
\[
 e(G[B_1])=e(G_1)-e(H[V_1])-e(G[A_1])
 \ge n_1(n_1+1)-f(n_1)-\binom{n_1}{2}=1.
\]
Choose an edge of $G[B_1]$ and let $z,z'\in A_1$ be the vertices
matched by $M$ to its ends. Replacing these two matching edges in
$G_1$ by the chosen edge gives a perfect matching of $G_1-z-z'$.

Since $e(G_2)=n_2(n_2+1)$, some vertex $c$ of $G_2$ has degree
greater than $n_2$. Let $d$ be the mate of $c$ in $M$. Both ends of
some other edge $xy$ of $M$ in $G_2$ are adjacent to $c$, for
otherwise $d_{G_2}(c)\le 1+(n_2-1)=n_2$. Thus $\{z,z',c\}$ and
$\{d,x,y\}$ are the parts of a $K_{3,3}$ in $G$. The perfect matching
of $G_1-z-z'$ together with the edges of $M$ outside $V_1$ other
than $cd,xy$ matches the remaining vertices. This conformal $K_{3,3}$
contradicts Lemma~\ref{lem:heredity}.
\end{proof}

\begin{proof}[Proof of Theorem~\ref{thm:main}]
We proceed by induction on $n$. For $n=1$, the only graph is $K_2$.
Theorem~\ref{thm:smallbound} gives the result for $2\le n\le6$.
Let $n\ge7$ and suppose that the theorem holds for all smaller
positive integers. Since $H_n^1$ and $H_n^2$ attain the bound by
Theorem~\ref{thm:examples}, it suffices to consider $e(G)\ge n(n+1)$
and prove that $G$ is isomorphic to one of these graphs.

By Lemma~\ref{lem:heredity} and the induction hypothesis, every
conformal induced subgraph of $G$ on
$2r$ vertices with $1\le r<n$ has at most $r(r+1)$ edges.
By Lemma~\ref{lem:components}, choose an optimal partition $(A,B)$
such that $H=G[A,B]$ is matching covered. For each $uv\in E(H)$,
there is a perfect matching of $H$ containing $uv$. Thus $G-u-v$
is conformal and $e(G-u-v)\le(n-1)n$. For $X=\{u,v\}$, we have
$|\delta_G(X)|=d_G(u)+d_G(v)-2$ and similarly for $H$.
By~\eqref{eq:exchange},
\begin{equation}
  2n+1\le e(G)-e(G-u-v)+1=d_G(u)+d_G(v)
                  \le 2\bigl(d_H(u)+d_H(v)\bigr)-2 .
 \label{eq:criticaldegree}
\end{equation}
Thus $d_H(u)+d_H(v)\ge n+2$. Since $H$ is Pfaffian by
Lemma~\ref{lem:heredity} and $n\ge7$, Lemma~\ref{lem:core} gives
$H=F_n$ after relabeling.

Suppose that $a_1$ has a neighbor in $A$ and $b_n$ has a neighbor
in $B$. By Lemma~\ref{lem:minor}, every edge of $G[A]$ meets
$\{a_{n-1},a_n\}$ and every edge of $G[B]$ meets $\{b_1,b_2\}$.
Hence $a_2$ and $b_3$ each have at most two neighbors in their own
part. Since $a_2b_3\in E(H)$, \eqref{eq:criticaldegree} gives
\[
 2n+1\le d_G(a_2)+d_G(b_3)\le (3+2)+(n-1+2)=n+6,
\]
a contradiction since $n\ge7$. Thus $a_1$ or $b_n$ has degree two
in $G$. By the symmetry $a_i\leftrightarrow b_{n+1-i}$ of $F_n$, we may assume
that $N_G(a_1)=\{b_1,b_2\}$.

Applying~\eqref{eq:criticaldegree} to $a_1b_1$ and $a_1b_2$ gives
$d_G(b_1)=d_G(b_2)=2n-1$. Let $J=G-a_1-b_1$. Since $J$ is conformal
and deleting $a_1,b_1$ removes $2+(2n-1)-1=2n$ edges, we have
\[
 n(n+1)\le e(G)=e(J)+2n\le(n-1)n+2n=n(n+1).
\]
Thus $e(G)=n(n+1)$ and $e(J)=(n-1)n$. By induction,
$J\cong H_{n-1}^k$ for some $k\in\{1,2\}$. Since $b_2$ is universal
in $J$ and any two universal vertices can be interchanged by an
automorphism, we may give $b_2$ the label $2n-2$ in $H_{n-1}^k$.
Increase each label by one and give $a_1,b_1$ the labels $1,2n$,
respectively. On $V(J)$ the threshold in~\eqref{eq:families}
increases from $2n-2$ to $2n$ and the exceptional pair becomes
$(n-k,n)$. Vertex $1$ is adjacent just to $2n-1$ and $2n$, and
vertex $2n$ is universal. Hence $G\cong H_n^k$.
\end{proof}

We call a Pfaffian graph on $2n$ vertices with a perfect matching
\emph{extremal} if it has $n(n+1)$ edges.

\begin{corollary}\label{cor:counts}
For $n\ge4$, each extremal graph on $2n$ vertices has exactly two
universal vertices and exactly one vertex of degree two. The latter
is adjacent to both universal vertices, and deleting it and either
neighbor gives an extremal graph on $2n-2$ vertices. If a
Pfaffian graph $G$ on $2n$ vertices has a perfect matching and minimum
degree at least three, then $e(G)\le n(n+1)-1$ for $n\ge4$.
The graphs $H_n^1,H_n^2$ are nonisomorphic for every $n\ge3$.
\end{corollary}
\begin{proof}
By Theorem~\ref{thm:main}, it suffices for the first two assertions to
consider $H_n^k$ with $k\in\{1,2\}$ and $n\ge4$. By~\eqref{eq:families},
the only neighbors of $1$ are the universal vertices $2n-1,2n$.
Each of $2,\ldots,2n-3$ is adjacent to $2n-2$ as well as to the two universal vertices. Moreover, vertex $2n-2$ is adjacent to vertex $2$. Thus every vertex
other than $1$ has degree at least three. Deleting $1,2n$
and decreasing each remaining label by one gives $H_{n-1}^k$,
which is extremal by Theorem~\ref{thm:examples}. The two universal
vertices are interchangeable. The bound for minimum
degree at least three now follows from Theorem~\ref{thm:main}.
Finally, by Theorem~\ref{thm:examples}, the graphs $H_n^1,H_n^2$ have $6\cdot2^{n-3}$ and
$7\cdot2^{n-3}$ perfect matchings, respectively. So $H_n^1$ and $H_n^2$ are nonisomorphic.
\end{proof}

\section{Graphs one edge below the bound}\label{sec:onebelow}

For a graph $G$ of order $2n$, let $\varepsilon(G)=n(n+1)-e(G)$.
Let $v\in V(G)$. Denote by $D_v(G)$ the graph obtained from $G$ by
adding two new vertices $u,v'$, the edges $uv,uv',vv'$ and an edge
$v'w$ for each $w\in N_G(v)$. When $v$ is universal, this reverses
the deletion in the proof of Theorem~\ref{thm:main}.

To \emph{bicontract} a vertex of degree two with distinct neighbors,
contract both incident edges, delete loops and retain one edge from
each resulting class of parallel edges.

\begin{lemma}\label{lem:bicontract}
{\upshape\cite{FL}}
Let $G$ be a connected graph with a perfect matching, and let $u$ have
degree two with two nonadjacent neighbors in $G$. Bicontracting $u$
gives a graph that is Pfaffian if and only if $G$ is Pfaffian.
Parallel copies arising in the contraction may equivalently be kept
and given the same orientation.
\end{lemma}

\begin{corollary}\label{lem:duplicate}
Let $G$ be a graph on $2n$ vertices with a perfect matching and
$v\in V(G)$. Then $D_v(G)$ is Pfaffian if and only if $G$ is
Pfaffian. Moreover,
\[
 \pmat(D_v(G))=2\pmat(G),\qquad
 \varepsilon(D_v(G))=\varepsilon(G)+2n-1-d_G(v).
\]
\end{corollary}
\begin{proof}
Every perfect matching of $D_v(G)$ uses $uv$ or $uv'$, so $vv'$
belongs to none. For a conformal even cycle $C$ of $D_v(G)$, each
perfect matching of $D_v(G)-V(C)$ extends in two ways along $C$.
Thus $vv'$ occurs neither on $C$ nor in any such matching.
Deleting $vv'$ preserves the conformal even
cycles, and any Pfaffian orientation after deletion extends across
$vv'$ in either direction.

After deleting $vv'$, bicontracting $u$ recovers $G$, since each pair
$vw,v'w$ with $w\in N_G(v)$ becomes a single edge. The component
containing $u$ has a perfect matching, obtained by adding $uv'$ to a
perfect matching of the component of $G$ containing $v$.
Lemma~\ref{lem:bicontract} gives the Pfaffian equivalence on this
component. All other components have perfect matchings, so an even
cycle is conformal in its component exactly when it is conformal in
the whole graph. This proves the equivalence for $G$.

A perfect matching $M$ of $G$ with $vw\in M$ gives the two matchings
\[
  M\cup\{uv'\}\;\;\;\text{and}\;\;\;(M\setminus\{vw\})\cup\{uv,v'w\}
\]
of $D_v(G)$. Every perfect matching has exactly one of these forms
according as it uses $uv'$ or $uv$, and in each case $M$ is uniquely
recovered. The operation adds $d_G(v)+3$ edges, so the change in the
deficit is $(n+1)(n+2)-n(n+1)-(d_G(v)+3)=2n-1-d_G(v)$.
\end{proof}

\begin{proposition}\label{prop:deficitone}
For each $n\ge4$ there exists a Pfaffian graph $G_n$ on $2n$ vertices
with a perfect matching and $n(n+1)-1$ edges that is not a spanning
subgraph of any extremal graph of that order.
\end{proposition}
\nopagebreak[4]
\begin{proof}
Let $G=H_{n-1}^1$. Its vertices $2n-3,2n-2$ are universal.
Vertex $1$ has precisely these two neighbors, since the exceptional
edge in~\eqref{eq:families} is $\{n-2,n-1\}$ and $n-2\ge2$. Thus $G$
has no other universal vertex. Let $v=2n-4$. The threshold rule joins
$v$ to each vertex of index at least two other than $v$ itself, and
misses vertex $1$. Thus $d_G(v)=2n-4$.
Theorem~\ref{thm:examples} and Corollary~\ref{lem:duplicate} give a
Pfaffian graph $G_n=D_v(G)$ with a perfect matching and
$\varepsilon(G_n)=0+2n-3-(2n-4)=1$.

The vertices $v$ and $v'$ have degree $d_G(v)+2=2n-2$. Each of the two
old universal vertices gains $v'$ as a neighbor and misses $u$, hence
has degree $(2n-3)+1=2n-2$. These four vertices are pairwise adjacent.
Any other old vertex had degree at most $2n-4$ and gains at most one
neighbor. The new vertex $u$ has degree two. Thus the largest degree
in $G_n$ is $2n-2$, attained precisely by those four vertices.

An extremal graph on the same vertices containing $G_n$ would have
exactly one additional edge. A vertex can become universal on the
addition of that edge only if it is an endpoint of the edge and already
has degree $2n-2$. All four vertices of that degree are adjacent to
one another in $G_n$, so a missing edge has at most one of them as an
endpoint. The enlarged graph would have at most one universal vertex.
This contradicts Corollary~\ref{cor:counts}.
\end{proof}

\section*{Declaration of AI Use}

ChatGPT was used to assist in developing  the proofs. The authors independently verified all mathematical arguments, wrote the paper, and take full responsibility
for its content.

\end{document}